\documentclass[a4paper,11pt]{amsart}

\usepackage{amsmath,amsfonts,amssymb,amsthm}
\usepackage{txfonts}
\usepackage{latexsym,bm,graphicx}
\usepackage{mathrsfs}
\usepackage{color,xcolor}
\usepackage{mathtools,enumitem,needspace}
\usepackage[unicode,hidelinks,bookmarksdepth=3,bookmarksnumbered=true]{hyperref}

\title[Harmonic representatives of quasi-isometric maps]{Harmonic representatives of quasi-isometric maps  into non locally compact CAT(0) spaces}
\author{Chang-Yu Guo}
\address{Research Center for Mathematics and Interdisciplinary Sciences,
	Shandong University, Qingdao 266237, P. R. China; and
	Department of Physics and Mathematics, University of Eastern Finland,
	Joensuu 80101, Finland}
\email{changyu.guo@sdu.edu.cn}
\author{Hui-Chun Zhang}
\address{Department of Mathematics, Sun Yat-sen University,
	Guangzhou 510275, Guangdong, P. R. China}
\email{zhanghc3@mail.sysu.edu.cn}
\date{}
\thanks{C.-Y. Guo is supported by the Young Scientist Program of the Ministry of Science and Technology of China (No.~2021YFA1002200), the National Science Foundation of China (No.~12671095) and the Taishan Scholar Project.  H.-C. Zhang is financially supported by the National Natural Science Foundation of China (No.~12025109).}

\theoremstyle{plain}
\newtheorem{thm}{Theorem}[section]

\newtheorem{proposition}[thm]{Proposition}
\newtheorem{lemma}[thm]{Lemma}
\newtheorem{corollary}[thm]{Corollary}
\theoremstyle{definition}

\theoremstyle{remark}
\newtheorem{defn}[thm]{Definition}

\numberwithin{equation}{section}

\newcommand{\ls}{\leqslant}
\newcommand{\gs}{\geqslant}

\newcommand{\diam}{\text{\rm\,diam}}

\newcommand{\ip}[2]{\left<{#1},{#2}\right>}

\newcommand{\R}{\mathbb{R}}

\newcommand{\ol}[1]{\overline{#1}}

\newcommand{\mm}{\mathfrak m}

\begin{document}
	\begin{abstract}
		In this note, we prove a harmonic replacement theorem for energy-minimizing harmonic maps from RCD spaces into a complete $CAT(0)$ space, which need not be locally compact. As an immediate application, we show that every quasi-isometric map from a Hadamard manifold of pinched negative curvature into a complete Gromov-hyperbolic $ CAT(0)$ space lies at finite distance from a Lipschitz continuous, energy-minimizing harmonic map. This removes the a priori properness assumption in the main result of Sidler--Wenger [J. Differential Geom. 118 (2021)].
	\end{abstract}
	\maketitle
	
	\section{Introduction}\label{sec:intro}
	Recall that a map $f\colon X\to Y$ between two metric spaces $(X,d_X)$ and $(Y,d_Y)$ is called \emph{quasi-isometric} if there exist $L\gs1$ and $c>0$ such that 
	\begin{equation*} 
		L^{-1}\cdot d_X(x,x')-c\leq d_Y\big(f(x),f(x')\big)\ls L\cdot d_X(x,x')+c
	\end{equation*}
	for all $x,x'\in X$. 
	A natural problem in large-scale geometry is the following \emph{harmonic replacement problem}:
	
	\emph{Given a quasi-isometric map $f:X\to Y$, does there exist a harmonic map $h:X\to Y$ at bounded distance from  $f$, i.e., $\sup_{x\in X}d_Y(f(x),h(x))<\infty$?}
	
	When $X=Y=\mathbb H^2_{\mathbb R}$, the hyperbolic plane, Schoen formulated this problem \cite{schoen93}. Li and Wang extended Schoen's conjecture to the case where $X=Y$ is equal to a rank-one symmetric space of non-compact type \cite{liwang98}. The case where $X=Y$ is either a quaternionic hyperbolic space $\mathbb H^n_{\mathbb Q}$, $n\gs 2$, or the Cayley hyperbolic plane $\mathbb H^2_{\mathbb Ca}$, was already known from the work of Pansu \cite{Pansu}.  Markovi\'c settled the real hyperbolic cases $\mathbb H^2_{\mathbb R}$ and $\mathbb H^3_{\mathbb R}$ \cite{mark3,mark2}, and Lemm--Markovi\'c treated $\mathbb H_{\mathbb R}^n$ for any $n\gs 3$  \cite{lemmmark}. Benoist and Hulin proved Li--Schoen--Wang's conjecture for all rank-one symmetric spaces. Moreover, their results allow quasi-isometric maps between different symmetric spaces and pinched Hadamard manifolds \cite{r12,bh2}.
	
	For nonsmooth spaces, Sidler--Wenger gave the first result \cite{sw}. They proved that every quasi-isometric map from a pinched Hadamard manifold into a complete, locally compact, Gromov-hyperbolic $ CAT(0)$ space admits a globally Lipschitz energy-minimizing harmonic representative at bounded distance. Recently, Riestenberg--Smillie \cite{r1} extended Sidler--Wenger's result for harmonic maps from manifolds with Ricci curvature bounded below under some additional conditions. However, the target is still locally compact.

	In this note, we remove the target properness assumption in Sidler--Wenger's theorem as follows. 
	\begin{thm}  \label{main-thm-1}
		Let $X$ be a complete simply connected Riemannian manifold of dimension at least two, with $-b^2\le\sec_X\le-a^2<0$. Let $Y$ be a complete Gromov-hyperbolic $ CAT(0)$ space. For every quasi-isometric map $f:X\to Y$, there exists a globally Lipschitz energy-minimizing harmonic map $h:X\to Y$ such that $\sup_{x\in X}d_Y\big(h(x),f(x)\big)<+\infty$.
	\end{thm}

	The argument in \cite{bh2,sw} contains two main steps. The first step is to solve the Dirichlet problem on a sequence of exhausting domains $\Omega_j\Subset\Omega_{j+1}\Subset M$ to obtain the energy-minimizing harmonic maps $u_j:\Omega_j\to Y$. In the second step, the uniform local Lipschitz and displacement bounds, together with the properness of the target, allow us to apply the Arzel\`a--Ascoli theorem to obtain a locally uniformly convergent subsequence of $\{u_j\}$ and a harmonic limit map. The main difficulty is the second step. Without properness of the target, we need not even have a pointwise convergent subsequence of $\{u_j\}$, and the Arzel\`a--Ascoli theorem is no longer available. For example, consider 
	an orthonormal basis $\{e_j\}$ of $Y:=\ell^2$. The constant harmonic maps $u_j\equiv e_j$ from $M$ to $Y$ stay in the unit ball of $Y$ and satisfy $d_Y(e_j,e_k)=\sqrt2$ for $j\ne k$.

	To overcome this difficulty, we prove the following harmonic replacement theorem, which holds for more general energy-minimizing harmonic maps from finite-dimensional $ RCD(K,N)$ spaces into $CAT(0)$ spaces.  
	
	\begin{thm}[Harmonic replacement]\label{main-thm-2}
		Let $(X,d,\mm)$ be a noncompact $ RCD(K,N)$ space with $K\in\mathbb R$ and $N\in(1,\infty)$, and let $Y$ be a complete $ CAT(0)$ space. Suppose that $\Omega_j\Subset \Omega_{j+1}$ exhaust $X$ and $u_j:\Omega_j\to Y$ are energy-minimizing harmonic maps. Assume that for any bounded open set $U\subset X$, there exists $L_U>0$ such that $u_j|_U$ is an $L_U$-Lipschitz map for all sufficiently large $j$. If $g:X\to Y$ is locally bounded and
		\begin{equation*}
			d_Y(u_j(x),g(x))\ls\rho<+\infty,\qquad\forall x\in \Omega_j,
		\end{equation*}
		then there exists a locally Lipschitz harmonic map $h:X \to Y$ such that
		\begin{equation*}
			\sup_Xd_Y(h,g)\ls 5\rho.
		\end{equation*}
		Moreover, for any bounded open set $U\subset X$, $h$ is $C_{N,K}(L_U+\rho)$-Lipschitz on each ball $B_1(x)$ whenever $B_2(x)\subset U$. 
	\end{thm}

	As an application of Theorem~\ref{main-thm-2}, we obtain a useful criterion for the existence of a global harmonic representative: a locally Lipschitz map is within bounded distance from a harmonic map if and only if its harmonic extensions (along an exhaustion by domains satisfying the uniform exterior ball condition) are uniformly close to it; see Corollary~\ref{cor-uniform-displacement}. 
	
	We outline the proof of Theorem \ref{main-thm-2} as follows. We first show that there exists a subsequence of $\{u_j\}$ converging weakly to a map $p:X\to Y$. For each $x$, $p(x)$ is the asymptotic center of the selected subsequence at $x$ (cf.~\cite{jost94}). However, in general, the weak limit $p$ may not be harmonic. Second, we consider a sequence of exhausting domains $D_j\subset X$ and solve further Dirichlet problems on $D_j$ with boundary data $p$, obtaining maps $v_j:D_j\to Y$. The key point is to show that $\{v_j(x)\}_j$ is a Cauchy sequence for any $x\in X$, via a barrier method in \cite[Theorem 4.2]{r3}. 
	\smallskip 
	
	\noindent\textbf{Declaration of AI Use.} The authors used AI ChatGPT-6.0 only in Step~2 of the proof of Proposition~\ref{prop-3.2}, trying to prove that $\{v_m(x)\}_m$ is a Cauchy sequence. All other parts are developed by the authors, and they take full responsibility for that.

	\section{Preliminaries}\label{sec:prelim}
	
	On a metric measure space $(X,d,\mm)$, we always denote by $B_r(x)\subset X$ the ball with center $x$ and radius $r>0$. For any measurable subset $E\subset X$, we denote $L^p(E):=L^p(E,\mm)$ and, when $0<\mm(E)<\infty$, $\fint_E fd\mm:=\frac{1}{\mm(E)}\int_Efd\mm$ for any $f\in L^1(E).$

	\subsection{CAT(0) spaces}\label{sec:pre-cat}

	A metric space $(Y,d_Y)$ is \emph{geodesic} if every two points $z,w\in Y$ can be joined by a curve whose length equals $d_Y(z,w)$. Such a curve is called a geodesic from $z$ to $w$.  We denote by $z_t$, $t\in[0,1]$, the point at parameter $t$ on the constant-speed geodesic from $z$ to $w$.
	A complete geodesic metric space $(Y,d_Y)$ is a $CAT(0)$ space if for any three points $y, z,w\in Y$ and any geodesic from $z$ to $w$, we have
	\begin{equation}\label{equ-2.1}
		d_Y^2(y,z_t)\le(1-t)d_Y^2(y,z)+td_Y^2(y,w)
		-t(1-t)d_Y^2(z,w).
	\end{equation}
	If $Y$ is $CAT(0)$, then for any $z,w\in Y$, the geodesic from $z$ to $w$  is unique \cite[Chapter II.1]{bh99}.
	For any four points $y_1,y_2,y_3,y_4\in Y$, we have
	\begin{equation}\label{equ-2.3}
		d^2_Y(y_1,y_3)+d^2_Y(y_2,y_4)\ls d^2_Y(y_1,y_2)+d^2_Y(y_2,y_3)+d^2_Y(y_3,y_4)+d^2_Y(y_4,y_1).
	\end{equation}


	\subsection{Basic calculus on RCD spaces}\label{sec:pre-rcd}
	
	Let $K\in \mathbb R$ and $N\in[1,+\infty]$; Sturm \cite{stu06a,stu06b} and Lott--Villani \cite{LV09} introduced a generalized notion of Ricci lower bounds, called the \emph{curvature-dimension condition}, denoted by $CD(K,N)$, on a metric measure space $(X,d,\mm)$. Gigli \cite{gdist} refines the notion to the \emph{Riemannian curvature-dimension condition} $RCD(K,N)$ .   We refer readers to \cite{gigoverview,eks,ams16,r13,amb18} for the precise definition of the RCD condition. 
	
	Let $(X,d,\mm)$ be an $RCD(K,N)$ space with $K\ls0$ and $N\in(1,+\infty)$, and let $\Omega\subset X$ be an open set. For a locally Lipschitz continuous function $f\in Lip_{\rm loc}(\Omega)$, the  
	\emph{pointwise Lipschitz constant} is given by
	\begin{equation}\label{equ:BRHMHF-2.1}
		|\nabla f|(x):= \limsup_{y\to x}\frac{|f(y)-f(x)|}{d(x,y)} 
	\end{equation}
	if $x$ is not isolated, and $|\nabla f|(x)=0$ otherwise. The Sobolev space 
	$W^{1,2}(\Omega)$ is the closure of the functions in $Lip_{\rm loc}(\Omega)$ with finite Sobolev norm under 
	the norm
	\begin{equation*}
		\|f\|^2_{W^{1,2}(\Omega)}:=\|f\|^2_{L^2(\Omega)}+\||\nabla f|\|^2_{L^2(\Omega)}.
	\end{equation*}
	The space $W^{1,2}_0(\Omega)$ is the closure of $Lip_c(\Omega)$ under the $W^{1,2}(\Omega)$-norm, where $Lip_c(\Omega)$ is the space of all Lipschitz functions $f$ with compact ${\rm supp}(f)\subset\Omega$.
	Since the space $W^{1,2}(\Omega)$ is a Hilbert space, polarization shows (see \cite{gdist}) that for any $f,g\in W^{1,2}(\Omega)$ the limit
	\begin{equation*} 
		\ip{\nabla f}{\nabla g}:=\lim_{\epsilon\to0^+}\frac{|\nabla (f+\epsilon g)|^2-|\nabla f|^2}{2\epsilon}
	\end{equation*}
	exists almost everywhere and is in $L^1(\Omega)$.

	\begin{defn}
		Given a function $f\in W^{1,2}_{\rm loc}(\Omega)$,  its {\it distributional Laplacian} $\mathbf\Delta  f$ is defined as a (linear) functional
		\begin{equation*}
			{\bf \Delta} f(\phi):=-\int_\Omega \ip{\nabla f}{\nabla \phi} d\mm,\qquad \forall \phi\in Lip_c(\Omega).
		\end{equation*}
		If this functional is represented by a signed Radon measure, we call that measure the {\it measure-valued Laplacian} of $f$.
	\end{defn}

	
	A function $f\in W^{1,2}_{\rm loc}(\Omega)$ is called {\it subharmonic} on $\Omega$ if ${\bf\Delta}f\gs0 $ in the sense of distributions. It is called {\it harmonic} on $\Omega$ if both $f$ and $-f$ are subharmonic on $\Omega$.

	It is known (see, for example, \cite[Theorem~7.17]{cheeger99}) that every continuous subharmonic function 
	satisfies the maximum principle, which states that if $\Omega$ is a bounded domain with nonempty boundary and $f\in W_{\rm loc}^{1,2}(\Omega)\cap C(\overline\Omega)$ is subharmonic on $\Omega$, then 
	$$\max_{\overline\Omega}f\ls \max_{\partial\Omega}f.$$

	We need the following convergence result, which is well-known to experts.
	\begin{lemma}\label{lem-convergence}
		Let $\Omega\subset X$ be a bounded open set. Suppose that $\{f_k\}_{k\in\mathbb N} $ is a family of subharmonic functions on $\Omega$. Assume that $\lim_{k\to+\infty}f_k(x)=f(x)$ and $\{f_k\}$ is bounded uniformly on $\Omega$. Then $f$ is  subharmonic on $\Omega$.
	\end{lemma}
	\begin{proof}
		Take any subdomain $\Omega'\Subset\Omega$. Put $M=\sup_k\|f_k\|_{L^\infty(\Omega)}$. By the Caccioppoli inequality for the nonnegative subharmonic functions $f_k+M$,
		$$\||\nabla f_k|\|_{L^2(\Omega')}\ls C_{\Omega',\Omega}\cdot \|f_k+M\|_{L^2(\Omega)}.$$
		By the uniform boundedness of $\{f_k\}$ on $\Omega$, we conclude that $\{f_k\}$ is bounded in $W^{1,2}(\Omega')$. Since dominated convergence gives $f_k\to f$ in $L^2(\Omega')$, boundedness in $W^{1,2}(\Omega')$ implies that there exists a subsequence of $\{f_k\}$, denoted by $\{f_k\}$ again, such that $f_k$ converges weakly to $f$ in $W^{1,2}(\Omega')$, as $k\to\infty$. In particular, $f\in W^{1,2}(\Omega')$.
		
		For any $\phi\in Lip_c(\Omega')$, $\phi\gs 0$, the weak convergence $f_k\rightharpoonup f$ in $W^{1,2}(\Omega')$, as $k\to\infty$, implies 
		$$\int_{\Omega'}\ip{\nabla f}{\nabla \phi}d\mm=\lim_{k\to+\infty}\int_{\Omega'}\ip{\nabla f_k}{\nabla \phi}d\mm \ls0,$$
		since $f_k$ is subharmonic for each $k$. This yields that $f$ is subharmonic on $\Omega'$. The arbitrariness of $\Omega'\Subset\Omega$ ensures that $f$ is subharmonic on $\Omega$.	
	\end{proof}

	\subsection{Harmonic maps from $RCD(K,N)$ into $CAT(0)$ spaces}\label{sec:pre-ks}

	Let $(X,d,\mm)$ be an $RCD(K,N)$ space with $K\ls 0$ and $N\in(1,+\infty)$, let $\Omega\subset X$ be a bounded open subset with $\mm(X\setminus\Omega)>0$, and let $(Y,d_Y)$ be a $CAT(0)$ space. The space $L^2(\Omega,Y)$ denotes the space of Borel measurable maps $u:\Omega\to Y$ with separable range such that for some $y\in Y$ (hence for all $y\in Y$)  the function $d_Y(y,u(\cdot))$ is in $L^2(\Omega)$. To define the Dirichlet energy of an $L^2(\Omega,Y)$ map, Korevaar--Schoen \cite{ks93} introduced an approach via the weak convergence of functionals. Independently, Jost \cite{jost94,jost95} provided a method via $\Gamma$-convergence. These approximations were later adapted and modified by Kuwae--Shioya \cite{kuwaeshioya} and   Gigli--Tyulenev \cite{r2} into the following form: for any map $u\in L^2(\Omega,Y)$,  the approximating energy of $u$ at scale $\varepsilon>0$ is defined by
	$$   e_{2,\varepsilon }[u](x):= \fint_{B_\varepsilon (x)} \frac{d_Y^2(u(x), u(y))}{\varepsilon^2}d\mm(y)   $$
	whenever $B_\varepsilon (x)\subset \Omega$, and otherwise $  e_{2,\varepsilon}[u](x)=0$.   A map $u\in L^2(\Omega,Y)$ belongs to $W^{1,2}(\Omega,Y)$ if there exists a function $e_u(x)\in L^1(\Omega)$, called the energy density of $u$, such that 
	$$\lim_{\varepsilon\to0^+} e_{2,\varepsilon}[u]=e_u\ \ {\rm in}\ \ L^1_{\rm loc}(\Omega).$$ 
	In such a case, the (Dirichlet) energy of $u$ is defined by 
	\begin{equation*}\label{equ:Dirichlet-energy-of-map}
		E[u]:=\int_\Omega e_u(x)d\mm(x),
	\end{equation*}
	and for any measurable subset $A\subset \Omega$, $E[u](A):=\int_Ae_u(x)d\mm(x).$
	
	Remark that some other notions of energy of a map $u\in L^2(\Omega,Y)$ have been developed in \cite{jost97,jost98,hkst,ohta,guo21}.

	\begin{defn}\label{BR-def-1.2}
		(1)  A map $u\in W^{1,2}(\Omega, Y)$ is called a { \emph{(energy-minimizing) harmonic map}} on $\Omega$ if it solves the Dirichlet problem for some prescribed boundary value $u_0 \in W^{1,2}(\Omega, Y)$. Precisely,
		given a map $u_0\in W^{1,2}(\Omega,Y)$, we require $d_Y(u,u_0)\in W^{1,2}_0(\Omega)$ and
		$$E[u]= \min \left\{ E[v]:\ v\in W^{1,2}(\Omega,Y) \ {\rm such \ that }\ d_Y\big(v(x),u_0(x)\big) \in W^{1,2}_0(\Omega)\right\}.$$
		
		(2)  A map $u\in W^{1,2}_{\rm loc}(X,Y)$ is called harmonic if it is harmonic on any ball $B_R(x)\subset X$.
	\end{defn}
	
	It is well-known that for any  $u_0\in W^{1,2}(\Omega,Y)$ the harmonic map $u$ with the boundary data $u_0$ exists uniquely (see, for example, \cite[Theorem~6.4]{r2}).

	We need the following regularity estimates in \cite{r3,zz18,r5,r4}.
	\begin{lemma}\label{lem-2.4}
		Let $u:\Omega\to Y$ be a harmonic map with boundary value $u_0$. Then we have
		\begin{itemize}
			\item[(1)] For any ball $B_R(x_0)\subset \Omega$,  we have
			$$\sup_{x,x'\in B_{R/2}(x_0), \ x\not=x'}\frac{d_Y(u(x),u(x'))}{d(x,x')}\ls  C_{N,K,R} \cdot {\rm diam}\big(u(B_R(x_0))\big),$$
			where  $C_{N,K,R}$ depends only on $N,K$ and $R$.
			\item[(2)] If $u_0\in\operatorname{Lip}(\overline\Omega,Y)$ and $\Omega$ satisfies a uniform exterior ball condition (i.e., there exists $\delta>0$ such that the following holds: for any $x\in \partial\Omega$ there is a ball $B_\delta(x')$ such that $B_\delta(x')\cap \Omega=\emptyset$ and $d(x,x')=\delta$), then $u$ extends continuously to $\overline\Omega$ with $u=u_0$ on $\partial\Omega$.
			\item[(3)] If $u,v$ are two bounded harmonic maps from $\Omega$ to $Y$, then the function $d_Y^2\big(u(x),v(x)\big)$ is subharmonic on $\Omega$.
		\end{itemize}
	\end{lemma}
	\begin{proof}
		Item (1) comes from \cite[Theorem~1.1]{r4}. Item (2) is in \cite[Theorem~1.3(2)]{r3}. Item (3) comes from \cite[Theorem 3.4]{hzz26}. It can also be understood as follows. The map $(u,v)$ is harmonic into $Y\times Y$ with the product metric. The function $(y,z)\mapsto d_Y^2(y,z)$ is convex and Lipschitz on bounded convex subsets, so (3) follows from \cite[Theorem~6.5]{r4}.
	\end{proof}
	
	The following lemma gives the domains that satisfy a uniform exterior ball condition.
	\begin{lemma}\label{lem-2.5}
		Let $x_0\in X$. For any $R>\delta>0$, $R<{\rm diam}(X)/4$, there exists a domain $ D$ such that $D$ satisfies the uniform exterior ball condition with radius $\delta$ and 
		$$ B_{R+\delta}(x_0)\subset D\subset B_{R+2\delta}(x_0).$$
	\end{lemma}
	
	\begin{proof} This fact is well-known to experts, however, we include a proof here for completeness.
		Let $D$ be the component containing $x_0$ of the open set
		$$\{x\in B_{R+2\delta}(x_0): \ d(x,\partial B_{R+2\delta}(x_0))> \delta\}.$$
		The triangle inequality and the connectedness of $B_{R+\delta}(x_0)$ give $B_{R+\delta}(x_0)\subset D$. Take any $x\in \partial D$. There exists a nearest point $y_x\in \partial B_{R+2\delta}(x_0)$ such that $d(x,y_x)= \delta$. For any $z\in D$, we have $d(z,y_x)\gs d(z,\partial B_{R+2\delta}(x_0))>\delta$; hence $D\cap B_\delta(y_x)=\emptyset.$
		The proof is complete. 
	\end{proof}

	\section{Harmonic replacement in a non-proper CAT(0) target}\label{sec:target}
	
	Throughout this section, we assume that $(X,d,\mm)$ is an $RCD(K,N)$ space with $K\ls 0$ and $N\in(1,+\infty)$, and that  $(Y,d_Y)$ is a complete $CAT(0)$ space.
	
	
	

	The purpose of this section is to show Theorem \ref{main-thm-2}. Let us begin with a variant of the Arzel\`a--Ascoli theorem on non-compact spaces.
	\begin{lemma}\label{lem-AA}
		Let $(Z,d_Z)$ be a nonempty separable complete metric space, and let $\{f_j\}_{j\gs1}$ be a sequence of continuous real-valued functions on $Z$. Suppose that
		\begin{equation*}
			\sup_{j\gs1}|f_j(z)|<\infty
			\qquad\forall z\in Z,
		\end{equation*}
		and that the sequence is equi-continuous at every $z\in Z$. (I.e., for each $\varepsilon>0$ there is $\delta(z,\varepsilon)>0$ such that $|f_j(z)-f_j(z')|<\varepsilon$ for any $ j\gs 1$ whenever $d_Z(z,z')<\delta(z,\varepsilon)$.)
		
		Then there exist a subsequence  $f_{j_k}$ and a continuous function $f$ on $Z$ such that 
		$\lim_{k\to\infty}f_{j_k}(z)=f(z)$ for all $z\in Z$.  
	\end{lemma}
	
	\begin{proof}
		This is a special case of \cite[p.~55, before Theorem~4]{beer}. For completeness, we include the proof here.
		
		Take a countable dense subset  $\{z_1,z_2,\ldots\}$ in $Z$. For each $z_\ell$, $\{f_j(z_\ell)\}_{j\in\mathbb N}$ is bounded, and hence it has a convergent subsequence. By a diagonal argument, there exists a subsequence $\{f_{j_k}\}_k$ of $\{f_j\}_j$ such that, for each $z_\ell$, $f_{j_k}(z_\ell)$ converges as $k\to+\infty$. We set $f(z_\ell)=\lim_{k\to+\infty}f_{j_k}(z_\ell).$

		Fix any   $z\in Z$. For any $\varepsilon>0$, there exists $z_{\ell_0}$ in the ball $B(z,\delta(z,\varepsilon))$. From the equi-continuity at $z$, we have  
		\begin{equation*}
			\begin{aligned}
				|f_{j_k}(z)-f_{j_{k'}}(z)|&\ls |f_{j_k}(z)-f_{j_k}(z_{\ell_0})|+|f_{j_{k'}}(z)-f_{j_{k'}}(z_{\ell_0})|+|f_{j_k}(z_{\ell_0})-f_{j_{k'}}(z_{\ell_0})|\\ 
				&\ls 2\varepsilon+|f_{j_k}(z_{\ell_0})-f_{j_{k'}}(z_{\ell_0})|.
			\end{aligned}
		\end{equation*}
		For this $z_{\ell_0}$, there exists $N_0\in \mathbb N$ such that $|f_{j_k}(z_{\ell_0})-f_{j_{k'}}(z_{\ell_0})|<\varepsilon$ for all $k,k'\gs N_0$.
		Thus $|f_{j_k}(z)-f_{j_{k'}}(z)|<3\varepsilon$ for all $k,k'\gs N_0$. The arbitrariness of $\varepsilon$ implies that $\{f_{j_k}(z)\}_k$ is a Cauchy sequence. We define $f(z):=\lim_{k\to+\infty}f_{j_k}(z).$
		
		Finally, we want to show that $f$ is continuous on $Z$. Take any $z\in Z$. For any $\varepsilon>0$ and for any $z'  \in B(z,\delta(z,\varepsilon))$, by using the equi-continuity at $z$ again, we get  
		\begin{equation*}
			\begin{aligned}
				|f(z)-f(z')|&\ls |f(z)-f_{j_k}(z)|+|f_{j_{k}}(z)-f_{j_{k}}(z')|+|f_{j_k}(z')-f(z')|\\ 
				&\ls |f(z)-f_{j_k}(z)|+\varepsilon+|f_{j_k}(z')-f(z')|.
			\end{aligned}
		\end{equation*}
		Letting $k\to+\infty$, we conclude that $ |f(z)-f(z')|\ls \varepsilon$. Hence $f$ is continuous at $z$.
	\end{proof}
	
	In fact, we can also prove that for any compact set $\overline{K}\subset Z$, the subsequence $\{f_{j_k}\}_k$ converges uniformly to $f$ on $\overline{K}$. This fact will not be used in this note.

	We first prove Theorem \ref{main-thm-2} under the assumption that $Y$ is separable. That is:
	\begin{proposition}\label{prop-3.2}
		Let $(X,d,\mm)$ be a noncompact $ RCD(K,N)$ space with $K\in\mathbb R$ and $N\in(1,\infty)$, and let $Y$ be a separable complete $ CAT(0)$ space. Suppose $\Omega_j\Subset \Omega_{j+1}$ exhaust $X$ and $u_j:\Omega_j\to Y$ are energy-minimizing harmonic maps. Assume that for any bounded open set $U\subset X$, there exists $L_{ U}>0$ such that $u_j|_U$ is an $L_U$-Lipschitz map for all sufficiently large $j$. If $g:X\to Y$ is locally bounded and
		\begin{equation*}
			d_Y(u_j(x),g(x))\ls\rho<+\infty,\qquad\forall x\in \Omega_j,
		\end{equation*}
		then there exists a locally Lipschitz harmonic map $h:X \to Y$ such that
		\begin{equation*}
			\sup_Xd_Y(h,g)\ls 2\rho.
		\end{equation*}
		Moreover, for any bounded open set $U\subset X$, $h$ is $C_{N,K}(L_U+\rho)$-Lipschitz on each ball $B_1(x)$ whenever $B_2(x)\subset U$.
	\end{proposition}
	
	\begin{proof} \noindent{\it Step 1: The weak limit of a subsequence of $\{u_j\}$.} In this step, we will construct a weak limit for some subsequence of $\{u_j\}$ by using Lemma \ref{lem-AA}.
		
		For each $j\in\mathbb N$,, we set 
		$$F_j(x,y):=d_Y\big(u_j(x),y\big),\quad\forall x\in \Omega_j,\ y\in Y.$$
		By the triangle inequality, since the $u_j$ have a common Lipschitz bound on each compact $\bar K\subset X$ for all sufficiently large $j$, the sequence  $\{F_j\}$ is equi-continuous on $\bar K\times Y$. 
		For each $j\in\mathbb N$ and every $(x,y)\in \Omega_j\times Y$, we have 
		$$F_j(x,y)\ls d_Y\big(u_j(x),g(x)\big)+d_Y\big(g(x),y\big)\ls \rho+d_Y\big(g(x),y\big).$$ 
		By Lemma \ref{lem-AA} on each $\overline{\Omega_i}\times Y$ and a diagonal argument, there exist a subsequence $\{F_{j_k}\}$ and a continuous function $F(x,y)$ on $X\times Y$ such that 
		$$\lim_{k\to+\infty}F_{j_k}(x,y)=F(x,y),\quad \forall (x,y)\in X\times Y.$$
		Fix any $x\in X$. Since $(Y,d_Y)$ is a $CAT(0)$ space,   we have
		\begin{equation*} 
			F^2_{j_k}(x,z_t)\ls (1-t)F^2_{j_k}(x,z)+t F_{j_k}^2(x,w)
			-t(1-t)d^2_Y(z,w)
		\end{equation*}
		for all $z,w\in Y$ and $t\in[0,1]$. Letting $k\to +\infty$, we get
		\begin{equation} \label{equ-3.1}
			F^2(x,z_t)\ls (1-t)F^2(x,z)+t F^2(x,w)
			-t(1-t)d^2_Y(z,w)
		\end{equation}
		for all $z,w\in Y$ and $t\in[0,1]$. That is, $F^2(x,\cdot)$ is strongly convex on $Y$. By the midpoint case of (\ref{equ-3.1}), any minimizing sequence is Cauchy. Hence completeness and continuity give a unique minimum point. We define
		\begin{equation}\label{equ-3.2}
			s(x):=\min_{y\in Y} F^2(x,y),\qquad p(x):={\rm arg\!}\min_{y\in Y} F^2(x,y).
		\end{equation}  
		Here ${\rm arg\!}\min$ denotes the unique point of $Y$ at which $F^2(x,\cdot)$ attains its minimum. Thus $s(x)=F^2\big(x,p(x)\big)$ for all $x\in X$.
		
		Taking $z=p(x)$ in (\ref{equ-3.1}), we obtain
		\begin{align*}
			F^2(x,p(x))\ls F^2(x,z_t)\ls (1-t)F^2(x,p(x))+t F^2(x,w)
			-t(1-t)d^2_Y\big(p(x),w\big)
		\end{align*}
		for all $w\in Y$. This gives
		\begin{equation}\label{equ-3.3}
			s(x)+d^2_Y\big(p(x),w\big)\ls F^2(x,w),\qquad \forall w\in Y.
		\end{equation}
		In particular, by choosing $w= g(x)$, we get
		\begin{align}\label{equ-3.4}
			s(x)+d^2_Y\big(p(x), g(x)\big)& \ls F^2(x,  g(x))=\lim_{k\to\infty}d^2_Y(u_{j_k}(x),  g(x))\ls\rho^2.
		\end{align}

		Fix any bounded open set $U\subset X$. Then $\Omega_j\Supset U$ for all large $j$. We have  
		\begin{align*}
			\sqrt{s(x)}-\sqrt{s(x')}&\ls F(x,p(x'))-F(x',p(x'))\\
			&=\lim_{k\to+\infty}\Big(F_{j_k}(x,p(x'))- F_{j_k}(x',p(x'))\Big)\\
			&\ls \limsup_{k\to+\infty}d_Y\big(u_{j_k}(x),u_{j_k}(x')\big)\\
			&\ls L_U\cdot d(x,x')
		\end{align*}
		for any $x,x'\in U$. Hence, we get 
		\begin{equation}\label{equ-3.5}
			|\sqrt{s(x)}-\sqrt{s(x')}|\ls L_Ud(x,x'),\qquad \forall  x,x'\in U.
		\end{equation}
		Since $\sqrt{s}\ls\rho$ by (\ref{equ-3.4}), $s$ is $2\rho L_U$-Lipschitz on $U$. Applying (\ref{equ-2.3}) to $y_1=u_{j_k}(x), y_2=u_{j_k}(x'), y_3=p(x')$ and $y_4=p(x)$, we get
		\begin{align*}
			&d^2_Y\big(u_{j_k}(x),p(x')\big)+d^2_Y\big(u_{j_k}(x'),p(x)\big)\\
			\ls\  &  d^2_Y\big(u_{j_k}(x),u_{j_k}(x')\big)+d^2_Y\big(u_{j_k}(x'),p(x')\big)+ d^2_Y\big(p(x'),p(x)\big)+d^2_Y\big(p(x),u_{j_k}(x)\big)	
		\end{align*}
		for any $x,x'\in U$. Letting $k\to+\infty$, this implies
		\begin{align*}
			F^2\big(x,p(x')\big)+F^2\big( x',p(x)\big)\ls   L_U^2\cdot d^2(x,x') +s(x')+ d^2_Y\big(p(x'),p(x)\big)+s(x)
		\end{align*}
		for any $x,x'\in U$ (since $s(x)=F^2(x,p(x))$). By using (\ref{equ-3.3}) with $w=p(x')$, we get
		$$s(x)+d^2_Y\big(p(x),p(x')\big)\ls F^2(x,p(x')),$$
		and also $ s(x')+d^2_Y\big(p(x'),p(x)\big)\ls F^2(x',p(x)).$ Putting the three inequalities together, we conclude that
		\begin{align}\label{equ-3.6}
			d_Y\big(p(x),p(x')\big)&\ls  L_U \cdot d(x,x')\qquad \forall  x,x'\in U.
		\end{align}
		$ \ $

		\noindent{\it Step 2: The second replacement by Dirichlet solutions.}  Let $p(x)$ and $s(x)$ be given in the first step. If $p$ is harmonic, we are done. However, this is not true in general.

		By Lemma \ref{lem-2.5}, we take a sequence of exhausting open sets  $ D_m\subset X$, for some fixed point $x_0\in X$, such that  
		$$B_{m}(x_0)\subset D_m \Subset B_{m+1}(x_0),\quad \forall m\in \mathbb N.$$

		For each $m\in\mathbb N$, let $v_m:D_m \to Y$ be the energy-minimizing harmonic map with $v_m=p$ on $\partial D_m$, and let $a_m:D_m \to\R$ be a harmonic function with  $a_m=s$ on $\partial D_m$. According to Lemma \ref{lem-2.4}(2), we have  $v_m\in C(\overline{D_m},Y)$ and $a_m\in C(\overline{D_m})$. 
		Notice that $Y$ is a complete $CAT(0)$ space. Thus $v_m$ exists uniquely.  
		
		Fix $m\in \mathbb N$. According to Lemma \ref{lem-2.4}(3), the function $F^2_{j_k}(x,v_m(x))$ is subharmonic on $D_m$ for all $k$ large enough. Notice that 
		$$ F_{j_k}\big(x,v_m(x)\big)\ls d_Y(g(x),u_{j_k}(x))+d_Y(g(x),v_m(x))\ls \rho+d_Y(g(x),v_m(x)).$$
		Since $g$ is locally bounded and $v_m$ is continuous on the compact set $\overline{D_m}$, this is a uniform bound on $D_m$. By Lemma \ref{lem-convergence}, we conclude that $F^2\big(x,v_m(x)\big)$ is subharmonic on $D_m$. Notice that 
		$F^2(x,v_m(x))$ is in $C(\overline{D_m})$ and that $F^2(x,v_m(x))=F^2(x,p(x))=s(x)=a_m(x)$ on $\partial D_m$. By using the maximum principle, (\ref{equ-3.3}) and (\ref{equ-3.4}), we conclude that
		\begin{equation}\label{equ-3.7}
			s(x)+ d_Y^2\big(p(x),v_m(x)\big)\ls F^2\big(x,v_m(x)\big)\ls  a_m(x)\ls \rho^2,\qquad \forall x\in \overline{D_m} 
		\end{equation} 
		for each $m\in \mathbb N.$

		For any $j>m$, note that $v_m=p$ and $a_m=s$ on $\partial D_m$. Thus
		$$
		d_Y^2(v_j,v_m)=d_Y^2(v_j,p)\ls a_j-s=a_j-a_m
		\quad\text{on }\partial D_m.
		$$
		Since $d^2_Y(v_j,v_m)$ is subharmonic and $a_j-a_m$ is harmonic on $D_m$, we conclude that
		\begin{equation}\label{eq:up-cauchy}
			d^2_Y\big(v_j(x),v_m(x)\big)\ls a_j(x)-a_m(x)
			\quad\text{on }\ol D_m\ \text{ for all } j>m.
		\end{equation}
		In particular, $a_j\gs a_m$ on $D_m$ whenever $j>m$ and $0\ls a_m\ls \rho^2$. Thus $a(x):=\lim_{m\to\infty} a_m(x)$ exists for all $x\in X$. Moreover, $a_m$ converges locally uniformly to $a$, by Yau's gradient estimate for the positive harmonic functions $1+a_m$ (see, for example, \cite[\S6]{zz16ly}). 
		
		By \eqref{eq:up-cauchy}, for every compact set $\bar K\Subset X$, we have  
		\begin{equation}\label{equ-cauchy}
			\sup_{j>m}\sup_{\bar K}d^2_Y\big(v_j(x),v_m(x)\big)
			\ls\sup_{\bar K}(a(x)-a_m(x))\longrightarrow0,\quad {\rm as}\ m\to\infty.
		\end{equation}
		This implies that $\{v_m(x)\}_m$ is   a Cauchy  sequence in $Y$. As  $Y$ is complete, it converges to a point $h(x)\in Y$ for each $x\in X$. Moreover, by \eqref{equ-cauchy}, we have 
		\begin{equation}\label{equ-3.10}
			\lim_{m\to+\infty}\sup_{\bar K}d^2_Y\big(h(x),v_m(x)\big)=0.
		\end{equation}

		$\ $
		
		\noindent{\it Step 3: harmonicity of $h$}. We next show that $h: X\to Y$ is harmonic.

		Fix any bounded open set $U\subset X$. Given any ball $B_2(x)\subset U$, (\ref{equ-3.7}) and (\ref{equ-3.6}) imply 
		$${\rm diam}\big(v_m(B_2(x))\big)\ls {\rm diam}\big(p(B_2(x))\big) +2\rho\ls 4L_{U}+2\rho,$$
		for all sufficiently large $m$. Therefore, by Lemma \ref{lem-2.4}(1), $v_m$ is   $C_{N,K}(L_U+\rho)$-Lipschitz on $B_1(x)$. 
		From (\ref{equ-3.10}),  we conclude that
		$$h \ {\rm is}\ C_{N,K}(L_U+\rho){\rm-Lipschitz \ on}\  B_1(x)$$ 
		for any $B_2(x)\subset U$.

		Take any bounded domain $D\subset X$ that satisfies a uniform exterior ball condition. Let $w: D \to Y$ be the energy minimizer with Lipschitz boundary data $w=h$ on $\partial D$. For all large $m$, as $d_Y^2(v_m,w)$ is subharmonic,  the maximum principle implies
		$$
		\sup_D d_Y(v_m,w)\le\sup_{\partial D}d_Y(v_m,h).
		$$
		Consequently, we have 
		\begin{align*}
			\sup_Dd_Y(h,w)
			&\le\sup_Dd_Y(h,v_m)+\sup_Dd_Y(v_m,w)\\
			&\le \sup_Dd_Y(h,v_m)+\sup_{\partial D}d_Y(v_m,h)\\
			&\le2\sup_{\overline{D}}d_Y(v_m,h)\xrightarrow{m\to\infty}0, \quad  {\rm by}\ (\ref{equ-3.10}).
		\end{align*}
		Hence $h=w$ on $D$, which implies that $h$ is an energy minimizer on $D$. 
		
		Fix any ball $B:=B_R(x)\subset X$. Take any $v\in W^{1,2}(B,Y)$ with $d_Y\big(h,v\big)\in W^{1,2}_0(B).$ From Lemma \ref{lem-2.5},  there exists a domain $D$ that satisfies a uniform exterior ball condition and $B\Subset D$. Define a map
		$$\tilde v=
		\begin{cases}
			v(x),& x\in B,\\
			h(x), & x\in D\setminus{B}.
		\end{cases}
		$$
		Then  $\tilde v\in W^{1,2}(D,Y)$ and  $d_Y(h,\tilde v)\in W^{1,2}_0(D)$. By the fact that $h$ is an energy minimizer on $D$, we have
		$$
		E[h](B)+E[h](D\setminus B)
		=E[h](D)\ls E[\tilde v](D)
		=E[v](B)+E[h](D\setminus B).
		$$
		It follows that 
		$E[h](B)\ls E[v](B). $  Therefore, $h$ is a harmonic map.

		Finally, by combining (\ref{equ-3.4}), (\ref{equ-3.7}) and (\ref{equ-3.10}), we conclude\begin{equation*}
			d_Y(h,g)\le d_Y(h,p)+d_Y(p,g)\ls 2\rho,
		\end{equation*}
		which completes the proof.
	\end{proof}

	We are now in a position to prove Theorem \ref{main-thm-2}.
	
	\begin{proof}[Proof of Theorem \ref{main-thm-2}] Each $u_j(\Omega_j)$ is separable in $Y$. We define
		$$Y_0:=\overline{{\rm conv}\Big(\cup_{j} u_j(\Omega_j)\Big)}.$$
		This is a separable closed convex subset of $Y$. Hence, it is also a $CAT(0)$ space, with respect to the distance $d_Y$. It is clear that $u_j:\Omega_j\to Y_0$ is an energy-minimizing harmonic map for each $j\in \mathbb N$.
		
		Let $\pi_{Y_0}: Y\to Y_0$ be the nearest-point projection. It is $1$-Lipschitz. Define
		$$g_0 =\pi_{Y_0}\circ g: X\to Y_0.$$
		Since $u_j(x)\in Y_0$ for any $x\in\Omega_j$, we have 
		$$d_Y\big(g(x),g_0(x)\big)\ls d_Y\big(g(x),u_j(x)\big) \ls \rho,\quad d_Y\big(u_j(x),g_0(x)\big)\ls 2\rho.$$
		Applying Proposition \ref{prop-3.2} to $u_j$, $Y_0$ and $g_0$, we obtain a harmonic map $h: X\to Y_0$ such that 
		$$d_Y(h(x),g_0(x))\ls 4\rho,\qquad x\in X.$$

		We next show that $h:X \to Y$ is also harmonic. Suppose not; there exist a ball $B:=B_R(x)\subset X$ and a map $w\in W^{1,2}(B,Y)$ with $d_Y(w,h)\in W^{1,2}_0(B)$ such that $E[w](B)<E[h](B).$ Notice that $\pi_{Y_0}$ is a $1$-Lipschitz map. We have $$\pi_{Y_0}\circ w\in W^{1,2}(B,Y_0),\qquad 
		d_Y(\pi_{Y_0}\circ w,h)\ls d_Y(w,h)\in W^{1,2}_0(B),$$
		(since  $h=\pi_{Y_0}\circ h$) and 
		$$E[\pi_{Y_0}\circ w ](B)\ls E[w](B)<E[h](B).$$This contradicts the fact that $h:B\to Y_0$ is an energy-minimizer. Therefore, $h:X \to Y$ is also harmonic.
		
		Finally, we have
		$$d_Y(h,g)\ls d_Y(h,g_0)+d_Y(g_0,g)\ls 5\rho.$$
		The proof is finished.
	\end{proof}

%
%

	As a corollary to  Proposition \ref{prop-3.2}, we obtain the following criterion for the harmonic replacement.

	\begin{corollary}\label{cor-uniform-displacement}
		Let $(X,d,\mm)$ and $Y$ be as in Theorem~\ref{main-thm-2}, and let $g:X\to Y$ be locally Lipschitz. Let $\Omega_j\Subset\Omega_{j+1}$ be an exhausting sequence of domains of $X$ by bounded domains, each satisfying a uniform exterior ball condition. For each $j$, let $u_j:\Omega_j\to Y$ be the energy-minimizing harmonic map with boundary values $g$. Then the following conditions are equivalent:
		\begin{enumerate}
			\item There exists a locally Lipschitz harmonic map $h:X\to Y$ such that
			\[
				\sup_{x\in X}d_Y(h(x),g(x))<\infty.
			\]
			\item The following uniform bound holds:
			\[
				M:=\sup_{j\in\mathbb N}\sup_{x\in\Omega_j}d_Y(u_j(x),g(x))<\infty.
			\]
		\end{enumerate}
	\end{corollary}
	
	\begin{proof}
		For each $j\in\mathbb N$, since $g|_{\overline{\Omega_j}}$ is Lipschitz, the Dirichlet solutions $u_j$ exist uniquely and extend continuously to $\overline{\Omega_j}$ with $u_j=g$ on $\partial\Omega_j$, by the Dirichlet theory recalled in Section~\ref{sec:pre-ks} and Lemma~\ref{lem-2.4}(2).
		
		Suppose first $(1)$ holds. Set $C:=\sup_Xd_Y(h,g)$. By Lemma~\ref{lem-2.4}(3), the function $d_Y^2(u_j,h)$ is subharmonic on $\Omega_j$ and continuous on $\overline{\Omega_j}$. Thus maximum principle implies
		\[
			\sup_{\Omega_j}d_Y(u_j,h)
			\ls\sup_{\partial\Omega_j}d_Y(g,h)\ls C.
		\]
		Consequently, $\sup_{\Omega_j}d_Y(u_j,g)\ls2C$ for every $j$. This proves $(2)$.
		
		Next, suppose $(2)$ holds. Fix a bounded open set $U\subset X$ and choose a ball $B_R(x_0)$ containing $U$. For all sufficiently large $j$, we have $B_{2R}(x_0)\subset\Omega_j$ and
		\[
			\diam\big(u_j(B_{2R}(x_0))\big)
			\ls\diam\big(g(B_{2R}(x_0))\big)+2M.
		\]
		It follows from Lemma~\ref{lem-2.4}(1) that $u_j$ are uniformly Lipschitz on $B_R(x_0)$ and hence also on $U$. Since $g$ is locally bounded, Theorem~\ref{main-thm-2} gives a locally Lipschitz harmonic map $h:X\to Y$ with $\sup_Xd_Y(h,g)\ls5M$. This proves $(1)$.
	\end{proof}

	\section{The Sidler--Wenger theorem without target properness}\label{sec:sw-extension}

	We apply Theorem \ref{main-thm-2} to quasi-isometric maps of pinched Hadamard manifolds. Let $X$ be an $n$-dimensional Hadamard manifold with pinched sectional curvature
	$$-b^2\ls {\rm sec}_X\ls -a^2$$
	for some $b>a>0$.

	We first recall the uniform harmonic approximations of Sidler and Wenger \cite[Proposition 6.1]{sw}. Their argument applies to non-proper targets.

	\begin{lemma}{\rm (Sidler and Wenger \cite[Proposition 6.1]{sw} for non-proper targets)} \label{lem-4.1}
		Let $(Y,d_Y)$ be a Gromov hyperbolic $CAT(0)$-space (not necessarily locally compact), and let $F:X\to Y$ satisfy
		\begin{equation}\label{equ-4.1}
			L^{-1}d(x,z)-c\ls d_Y(F(x),F(z))\ls Ld(x,z)
			\qquad\forall x,z\in X,
		\end{equation}
		for some $L\gs1$ and $c\gs0$. Fix $x_0\in X$. For $R>0$, let $u_R$ be the harmonic map on $B_R(x_0)$ with the boundary value $F|_{\partial B_R(x_0)}$. There exists $\rho\gs1$, independent of $R\gs1$, such that
		\begin{equation}\label{eq:sw-uniform-displacement}
			\sup_{\overline B_R(x_0)}d_Y(u_R,F)\le\rho.
		\end{equation}
	\end{lemma}
	
	\begin{proof}
		For locally compact targets, the estimate is proved in \cite[Proposition~6.1]{sw}. To apply its proof here, we need to check their argument without assuming local compactness of the target.
		
		The first step is to prove the boundary estimate \cite[Proposition~5.1]{sw} 
		\begin{equation*} 
			d_Y(u_R(x),F(x))
			\le\alpha\,d_X(x,\partial B_R(x_0))+\beta
		\end{equation*}
		with $\alpha,\beta$ independent of $R$. The argument uses the hyperbolic property of the 
		injective hull $E(F(X))$ and the Bonk--Schramm theorem \cite{bonk-schramm}, which provides a rough-similarity embedding of $E(F(X))$ into a finite-dimensional hyperbolic space, as follows. The Bishop--Gromov volume comparison on $X$ bounds the covering number of fixed-radius balls (see \cite[Lemma 4.2]{sw}), and $F(X)$ is at finite Hausdorff distance from its injective hull (see \cite[Lemma~5.2]{sw}). Together these facts give bounded growth of $E(F(X))$ at some scale.    This does not assert local compactness of $E(F(X))$ or $Y$.

		The second step is given in \cite[\S6]{sw}. Sidler and Wenger use the harmonic-measure cone bounds on $X$, interior Lipschitz estimates in Lemma \ref{lem-2.4}(1) and Gromov products; they do not depend on the properness of $Y$. The proof is finished.
	\end{proof}

	With Theorem \ref{main-thm-2} at hand, we are able to prove Theorem \ref{main-thm-1}.

	\begin{proof}[Proof of Theorem \ref{main-thm-1}]According to \cite[Proposition 4.1]{sw}, after replacing $f$ by a quasi-isometric map at bounded distance, we may assume that $f$ is globally Lipschitz continuous with Lipschitz constant $L>0$. 
		
		Fix a base point $x_0\in X$. For each $R>0$ such that $B_R(x_0)$ has a smooth boundary (by the Cartan-Hardamard theorem), there exists a unique continuous energy minimizer $u_R\in W^{1,2}_{f}(B_R(x_0),Y)$. By Lemma \ref{lem-2.4}(2), we know that  $u_R$ is continuous up to the boundary  $\partial B_R(x_0)$, and hence   $u_R|_{\partial B_R(x_0)}=f|_{\partial B_R(x_0)}$. 
		From Lemma \ref{lem-4.1}, there exists a constant $\rho\gs 1$ such that for every $R\gs 1$,
		$$d_Y\big(u_R(x),f(x)\big)\ls \rho, \qquad \forall\ x\in \overline{B_R(x_0)}.$$
		From this and Lemma \ref{lem-2.4}(1), we may follow \cite{sw} to conclude that $u_R$ is $L'$-Lipschitz continuous on $B_{R-4}(x_0)$, where the Lipschitz constant $L'$ is independent of $R.$

		Choose $R_j\to\infty$  and apply Theorem \ref{main-thm-2} with  $\Omega_j=B_{R_j}(x_0)$, $u_j=u_{R_j}$ and $g=f$. Since every bounded set of $X$ is contained in $B_{R_j-4}(x_0)$ for all large $j$, the required uniform local Lipschitz bounds follow from the estimate above. Thus we obtain a locally Lipschitz energy-minimizing harmonic map $u\colon X\to Y$ with $d_Y(u,f)\ls 5\rho$. 
		
		We now show that $u$ is globally Lipschitz. To this end, fix any ball $B_2(x)\subset X$. Since $f$ is $L$-Lipschitz and $d_Y(u,f)\ls 5\rho$, we have 
		$${\rm diam}(u(B_2(x)))\ls {\rm diam}(f(B_2(x)))+10\rho\ls 4L+10\rho.$$
		From Lemma \ref{lem-2.4}(1), we conclude that $u$ is $C_1:=C_{n,b}(4L+10\rho)$-Lipschitz on $B_1(x)$.   In general, given $x$ and $z$ in $X$, we may select  a unit-speed minimizing geodesic $\gamma\colon[0,\ell]\to X$ from $x$ to $z$ with  $0=t_0<\cdots<t_N=\ell$ and $t_{j+1}-t_j<1$. Then
		\[
		d_Y(u(x),u(z))\le
		\sum_{j=0}^{N-1}d_Y(u(\gamma(t_j)),u(\gamma(t_{j+1})))
		\le C_1\ell=C_1\cdot  d(x,z).
		\]
		Thus $u$ is globally Lipschitz. Since the two choices of $f$ are at bounded distance, $u$ also lies at bounded distance from the original map. This completes the proof.
	\end{proof}

	\noindent\textbf{Acknowledgements.}  The authors would like to thank Prof.~Stefan Wenger for posing this question and for pointing out a mathematical gap in a preliminary version of the manuscript.


\begin{thebibliography}{99}
		
		\bibitem{amb18} L. Ambrosio. \emph{Calculus, heat flow and curvature-dimension bounds in metric measure spaces}. In \emph{Proceedings of the International Congress of Mathematicians---Rio de Janeiro 2018}, vol.~I, World Scientific, 2018, 301--340.
		
		\bibitem{r13} L. Ambrosio, N. Gigli and G. Savar\'e. \emph{Metric measure spaces with Riemannian Ricci curvature bounded from below}. Duke Math. J. 163 (2014), 1405--1490.
		
		
		\bibitem{ams16} L. Ambrosio, A. Mondino and G. Savar\'e. \emph{On the Bakry--\'Emery condition, the gradient estimates and the local-to-global property of $\mathrm{RCD}^*(K,N)$ metric measure spaces}. J. Geom. Anal. 26 (2016), 24--56.
		
		\bibitem{beer} G. Beer. \emph{More on convergence of continuous functions and topological convergence of sets}. Canad. Math. Bull. 28 (1985), no.~1, 52--59. 
		
		\bibitem{r12} Y. Benoist and D. Hulin. \emph{Harmonic quasi-isometric maps between rank one symmetric spaces}. Ann. of Math. 185 (2017), 895--917. 
		
		
		\bibitem{bh2} Y. Benoist and D. Hulin. \emph{Harmonic quasi-isometric maps II: negatively curved manifolds}. J. Eur. Math. Soc. 23 (2021), 2861--2911. 
		
		
		\bibitem{bonk-schramm} M. Bonk and O. Schramm. \emph{Embeddings of Gromov hyperbolic spaces}. Geom. Funct. Anal. 10 (2000), no.~2, 266--306. 
		
		\bibitem{bh99} M. R. Bridson and A. Haefliger. \emph{Metric Spaces of Non-Positive Curvature}. Grundlehren Math. Wiss. 319, Springer, Berlin, 1999. 
		
		\bibitem{cheeger99} J. Cheeger. \emph{Differentiability of Lipschitz functions on metric measure spaces}. Geom. Funct. Anal. 9 (1999), no.~3, 428--517.
		
		\bibitem{eks} M. Erbar, K. Kuwada and K.-T. Sturm. \emph{On the equivalence of the entropic curvature-dimension condition and Bochner's inequality on metric measure spaces}. Invent. Math. 201 (2015), 993--1071. 
		
		
		\bibitem{gdist} N. Gigli. \emph{On the differential structure of metric measure spaces and applications}. Mem. Amer. Math. Soc. 236 (2015), no. 1113.  
		
		\bibitem{gigoverview} N. Gigli.  \emph{De Giorgi and Gromov working together}.  https://arxiv.org/abs/2306.14604, 2023.
		
		\bibitem{r4} N. Gigli. \emph{On the regularity of harmonic maps from $ RCD(K,N)$ to $ CAT(0)$ spaces and related results}. Ars Inven. Anal. (2023), Paper 5. 
		
		\bibitem{r2} N. Gigli and A. Tyulenev. \emph{Korevaar--Schoen's energy on strongly rectifiable spaces}. Calc. Var. Partial Differential Equations 60 (2021), Article 235. 
		
		
		\bibitem{guo21} C.-Y. Guo. \emph{Harmonic mappings between singular metric spaces}. Ann. Global Anal. Geom. 60 (2021), 355--399. 
		
		
		\bibitem{guo-wenger} C.-Y. Guo and S. Wenger. \emph{Area minimizing discs in locally non-compact metric spaces}. Comm. Anal. Geom. 28 (2020), no.~1, 89--112. 
		
		\bibitem{hzz26} B.-X. Han, H.-C. Zhang and X.-P. Zhu.
		\emph{Lipschitz regularity of harmonic map heat flows from $\mathrm{RCD}$ spaces into $\mathrm{CAT}(0)$ spaces}.
		https://arxiv.org/abs/2608.03442, 2026.
		
		
		
		\bibitem{hkst} J. Heinonen, P. Koskela, N. Shanmugalingam and J. T. Tyson. \emph{Sobolev classes of Banach space-valued functions and quasiconformal mappings}. J. Anal. Math. 85 (2001), 87--139.
		
		\bibitem{jost94} J. Jost. \emph{Equilibrium maps between metric spaces}. Calc. Var. Partial Differential Equations 2 (1994), 173--204. 
		
		\bibitem{jost95} J. Jost. \emph{Convex functionals and generalized harmonic maps into spaces of nonpositive curvature}. Comment. Math. Helv. 70 (1995), 659--673.
		
		\bibitem{jost97} J. Jost. \emph{Generalized Dirichlet forms and harmonic maps}. Calc. Var. Partial Differential Equations 5 (1997), 1--19.
		
		\bibitem{jost98} J. Jost. \emph{Nonlinear Dirichlet forms}. In \emph{New Directions in Dirichlet Forms}, AMS/IP Stud. Adv. Math. 8, 1998, 1--47.
		
		
		\bibitem{ks93} N. J. Korevaar and R. M. Schoen. \emph{Sobolev spaces and harmonic maps for metric space targets}. Comm. Anal. Geom. 1 (1993), 561--659. 
		
		
		\bibitem{kuwaeshioya} K. Kuwae and T. Shioya. \emph{Sobolev and Dirichlet spaces over maps between metric spaces}. J. Reine Angew. Math. 555 (2003), 39--75.
		
		
		\bibitem{lemmmark} M. Lemm and V. Markovi\'c. \emph{Heat flows on hyperbolic spaces}. J. Differential Geom. 108 (2018), 495--529. 
		
		
		\bibitem{liwang98} P. Li and J. Wang. \emph{Harmonic rough isometries into Hadamard space}. Asian J. Math. 2 (1998), 419--442.
		
		\bibitem{LV09} J. Lott and C. Villani. \emph{Ricci curvature for metric-measure spaces via optimal transport}. Ann. of Math. (2) 169 (2009), no.~3, 903--991. 
		
		\bibitem{mark3} V. Markovi\'c. \emph{Harmonic maps between 3-dimensional hyperbolic spaces}. Invent. Math. 199 (2015), 921--951.
		
		\bibitem{mark2} V. Markovi\'c. \emph{Harmonic maps and the Schoen conjecture}. J. Amer. Math. Soc. 30 (2017), 799--817. 
		
		\bibitem{r5} A. Mondino and D. Semola. \emph{Lipschitz continuity and Bochner--Eells--Sampson inequality for harmonic maps from $ RCD(K,N)$ to $ CAT(0)$ spaces}. Amer. J. Math. 148 (2026), 505--568.
		
		\bibitem{ohta} S.-I. Ohta. \emph{Cheeger type Sobolev spaces for metric space targets}. Potential Anal. 20 (2004), 149--175.
		
		\bibitem{Pansu} P. Pansu. \emph{M\'etriques de Carnot--Carath\'eodory et quasiisom\'etries des espaces sym\'etriques de rang un}. Ann. of Math. 129 (1989), 1--60. 
		
		
		\bibitem{r1} J. M. Riestenberg and P. Smillie. \emph{Harmonic maps to Hadamard spaces and a universal higher Teichm\"uller space}.  https://arxiv.org/html/2511.11469v3, 2026.
		
		\bibitem{schoen93} R. M. Schoen. \emph{The role of harmonic mappings in rigidity and deformation problems}. In \emph{Complex Geometry (Osaka, 1990)}, Lecture Notes in Pure and Appl. Math. 143, Marcel Dekker, New York (1993), 179--200.
		
		\bibitem{sw} H. Sidler and S. Wenger. \emph{Harmonic quasi-isometric maps into Gromov hyperbolic $ CAT(0)$-spaces}. J. Differential Geom. 118 (2021), 555--572. 
		
		
		\bibitem{stu06a} K.-T. Sturm. \emph{On the geometry of metric measure spaces. I}. Acta Math. 196 (2006), no.~1, 65--131. 
		
		\bibitem{stu06b} K.-T. Sturm. \emph{On the geometry of metric measure spaces. II}. Acta Math. 196 (2006), no.~1, 133--177.
		
		
		
		\bibitem{zz16ly} H.-C. Zhang and X.-P. Zhu. \emph{Local Li--Yau's estimates on $\mathrm{RCD}^*(K,N)$ metric measure spaces}. Calc. Var. Partial Differential Equations 55 (2016), Article~93.
		
		\bibitem{zz18} H.-C. Zhang and X.-P. Zhu. \emph{Lipschitz continuity of harmonic maps between Alexandrov spaces}. Invent. Math. 211 (2018), 863--934.
		
		\bibitem{r3} H.-C. Zhang and X.-P. Zhu. \emph{Boundary regularity of harmonic maps from RCD$(K,N)$ spaces to CAT$(0)$ spaces}. \href{https://doi.org/10.1360/SSM-2024-0057}{Science China Press}, (In Chinese),  English preprint available at https://arxiv.org/abs/2402.19179.
		
	\end{thebibliography}
\end{document}